\documentclass[conf]{new-aiaa}
\usepackage[utf8]{inputenc}

\usepackage{graphicx}
\usepackage{amsmath}

\usepackage{amsthm}
\usepackage[version=4]{mhchem}
\usepackage{siunitx}
\usepackage{longtable,tabularx}
\usepackage[linesnumbered, ruled, vlined]{algorithm2e}
\usepackage{algpseudocode}
\newcommand{\bs}[1]{\boldsymbol{#1}}
\newtheorem{theorem}{Theorem}[section]

\usepackage{subcaption}
\usepackage[capitalize]{cleveref}

\title{Low-Energy Trajectory Generation in the Circular Restricted Three Body Problem via Minimal Geodesics of a Randers Metric}

\author{Eden M. Zafran\footnote{Graduate Student, Department of  Mechanical and Aerospace Engineering, VECTR Lab, edenzafran@ucla.edu, AIAA Student Member.}, 
Samuel G. Gessow\footnote{Ph.D. Student, Department of Mechanical and Aerospace Engineering, VECTR Lab, sgessow@ucla.edu, AIAA Student Member.},  
and Brett T. Lopez \footnote{Assistant Professor, Department of Mechanical and Aerospace Engineering, VECTR Lab, btlopez@ucla.edu, AIAA Member.}}
\affil{University of California Los Angeles, Los Angeles, CA, 90025}

\begin{document}

\maketitle

\begin{abstract}
The construction of minimum $\Delta V$ trajectories in the Circular Restricted Three Body Problem (CR3BP) is a classical problem with modern significance as we aim to return to the Moon and increase the cadence and efficiency of space missions. 
In this work, we develop a geometric framework to identify lowest energy trajectories in the CR3BP by minimizing geodesics of a Randers metric that encodes the dynamics of the CR3BP. This framework is suitable for trajectory planning within the Solar System as many systems of interest can be modeled by the CR3BP. This framework can be used as a preliminary solver to obtain lowest-energy paths through three body systems considering only the gravitational effects from the primary bodies that can be further refined by higher-fidelity models incorporating tertiary bodies and other secondary effects. We demonstrate the efficacy of this framework by comparing trajectories found as minimal geodesics to portions of well-known periodic low-energy orbits in the CR3BP and the free-return trajectory of Artemis II. Periodic orbits were chosen as one of the benchmarks for our geodesic solver as they exhibit motion about well-known equilibrium points in the CR3BP without the addition or removal of energy, exhibiting movement along a single energy manifold.
\end{abstract}

\section{Introduction}
\label{section_1}

\lettrine{N}ASA's goal of returning to the moon in 2028, as well as new advances in space weather research, has spurred a revival of interest in exploration in both the cislunar and the Sun-Earth regions. The dynamics of spacecraft in both of these regions can be modeled by the Three Body Problem (3BP), the classical problem of determining the motion of three bodies solely under their own gravitational attraction given their initial momenta. A popular simplification of the 3BP, the Circular Restricted 3 Body Problem (CR3BP), considers one body as a point mass and assumes that the other two bodies are massive and in circular orbits about the system barycenter. Since the paths of the two massive bodies are known, the problem narrows down to determining the motion of the small body through the system. 

Often, the most pressing constraint in spacecraft trajectory design is the minimization of propellant use, quantified as $\Delta V$. Although high $\Delta V$ trajectories are useful for time-sensitive missions, low-energy trajectories that follow the natural potential gradient of the space can minimize $\Delta V$ --- in some cases even to zero as in the Genesis mission \cite{koon2000}. Various methods exist to identify trajectories between two points of interest while minimizing $\Delta V$, the most widely used of which are shooting methods. Although simple to implement, shooting methods are iterative and can be computationally intensive. Alternative methods that harness analytic geometry to identify trajectories that minimize $\Delta V$ in the 3BP have been proposed to decrease the computational cost and speed up computation time. An alternative approach first posed by Poincaré was to consider geodesics on surfaces to represent trajectories in dynamical systems \cite{poincare1905}. Poincaré proposed minimizing the Lagrangian action functional as a method of finding periodic solutions in the Planar Circular Restricted 3 Body Problem (PCR3BP), the CR3BP with the added constraint that all bodies are coplanar, a procedure we apply in the derivation central to this work \cite{poincare1896}. Additionally, he considered geodesics on closed, convex surfaces in \cite{poincare1905} and utilized the 3BP as an illustrative example.

The concept of low-energy dynamical channels through space has been extensively researched by Conley and McGehee \cite{conley1968,mcgehee1969}. Gomez utilized invariant manifolds to determine transfer trajectories \cite{gomez1993}, similar to what we present in this work, and Belbruno proposed Weak Stability Boundaries in \cite{belbruno1987}, regions in four plus body systems where the gravitational influences of the bodies balance and a small body can traverse with minimal propulsion between the massive bodies. Transfers to and from Earth, to lunar orbits and lunar libration orbits, as well as between Earth-centric parking orbits and Sun-Earth Halo orbits are examples of trajectories that have been treated with novel trajectory planning methods inspired by analytic geometry \cite{howell1994,parker2014}. Transfers between geocentric orbits can also be facilitated by harnessing the dynamics of the Earth-Moon 3BP \cite{he2021}. Previous missions like Muses-A/Hiten, Genesis, and the James Webb Space Telescope, among others, utilize low-energy trajectories to fulfill mission requirements \cite{belbruno1987,stalos1993,richon2022}. 

This work aims to harness the natural dynamics of the system to design spacecraft trajectories geometrically.
We use differential geometry, in particular a Randers metric to develop a geometric framework for identifying low-energy (no $\Delta V$ required) trajectories of the point mass in the three body problem given an initial state and a final position. In \cite{gessow2025}, we showed that minimum $\Delta V$ transfer orbits in the 2BP can be identified using a similar geometric framework, using a geodesic solver to identify low energy paths between an initial and a final orbit, then choosing the path that required the lowest $\Delta V$ to achieve that transfer trajectory. In this work, we extend this framework from a two-body system to a three-body system by modifying the metric defining the manifold that the trajectories travel on. With the prior information consisting of only the initial state and the final position, our method is able to accurately find periodic trajectories through planar three body systems. The main contribution is the geometric framework to which standard numeric optimization methods can be applied to identify low energy trajectories. 

The geometric method we developed is illustrated with numerical simulations in \cref{section_5} whose results are benchmarked against known periodic orbits reported in JPL's Three-Body Periodic Orbit Catalog, accessible at \url{https://ssd.jpl.nasa.gov/tools/periodic_orbits.html} with calculations from \cite{vaquero2018}. The as-flown trajectories of the Artmemis II mission, flown in April 2026, is accessed from the JPL Horizons system, accessible at \url{https://ssd.jpl.nasa.gov/horizons} or the Artemis II mission webpage \url{https://www.nasa.gov/missions/artemis/orion/track-nasas-artemis-ii-mission-in-real-time/} \cite{giorgini1996}. Our geometric method achieves the same result as forward-integrated trajectories to within $0.1\%$ RMSE in position. The geodesic solver can be used as an efficient method to identify low-energy paths between locations of interest in three-body systems. An alternative derivation that corroborates ours can be found in \cite{li2025spray}. Although the final results agree, the proof in \cite{li2025spray} was developed in a mathematical context and relies on an involved understanding of differential geometry. More broadly, the utilization of differential geometry as a path planning tool is also gaining traction in the robotics field \cite{jaquier2022}. 

\section{Circular Restricted 3 Body Problem Formulation}
\label{section_2}

The canonical formulation of the Circular Restricted Three Body Problem (CR3BP) treats the three bodies in a rotating reference frame in non-dimensional units. The rotating frame illuminates structures that would be otherwise obscured in the inertial frame. The standard problem formulation is referenced from \cite{koon2000} and \cite{szebehely1967}. The origin of the rotating frame is the barycenter of the 3-body system. The two primaries, $m_1$ and $m_2$, are assumed to be in circular orbits about the system's barycenter with $m_1 > m_2$. The third body is considered as a point mass much smaller than the primaries, $m_3 << m_1, m_2$. The x-axis of the rotating frame is defined as the line drawn from $m_1$ to $m_2$. The z-axis is in the direction of the angular velocity of the system, and the y-axis completes the right-handed coordinate system. Each 3-body system can be described by its mass parameter $\mu$, which is defined as
\begin{equation}
\mu = \frac{m_2}{m_1+m_2}.
\end{equation}

To non-dimensionalize the system, take the characteristic length $l^*$ as the distance between the two primaries $m_1$ and $m_2$, and the characteristic time as 
\begin{equation}
    t* = \sqrt{\frac{l^{*^3}}{(m_1+m_2)}}.
\end{equation}
To recover the physical dimensions of the problem, multiply the position vector by $l^*$ and the velocity vector by $l^*/t^*$. In the rotating frame, the distance $r_1$ between point mass $m_3$ to the primary $m_1$ and the distance $r_2$ of point mass $m_3$ to the primary $m_2$ are given as
\begin{equation}
r_1^2 = (x+\mu)^2 + y^2 + z^2,
\end {equation} 
\begin{equation}
r_2^2 = (x -(1 - \mu))^2 + y^2 + z^2.
\end {equation}

The effective potential ${\Omega}$ of the point mass $m_3$ under the influence of the primaries is given in \cref{eq:potential}, where the term $\frac{1}{2}(x^2 + y^2)$ accounts for the effect of viewing the system in a rotating frame. The gradients of \cref{eq:potential} are given in \cref{eq:potentialdx,eq:potentialdy,eq:potentialdz}.

\begin{equation}
\Omega = \frac{1}{2}(x^2 + y^2) + \frac{(1 - \mu)}{r_1} + \frac{\mu}{r_2}
\label{eq:potential}
\end{equation} 

\begin{equation}
\frac{\partial \Omega}{\partial x} = x - (1-\mu)\frac{x+\mu}{\sqrt{(x+\mu)^2+y^2+z^2}^3} - \mu \frac{(x-(1-\mu))}{\sqrt{(x-(1-\mu))^2+y^2+z^2}^3}
\label{eq:potentialdx}
\end{equation}

\begin{equation}
\frac{\partial \Omega}{\partial y} = y - (1-\mu)\frac{y}{\sqrt{(x+\mu)^2+y^2+z^2}^3} - \mu \frac{y}{\sqrt{(x-(1-\mu))^2+y^2+z^2}^3}
\label{eq:potentialdy}
\end{equation}

\begin{equation}
\frac{\partial \Omega}{\partial z} = \,\, -(1-\mu)\frac{z}{\sqrt{(x+\mu)^2+y^2+z^2}^3} - \mu \frac{z}{\sqrt{(x-(1-\mu))^2+y^2+z^2}^3}
\label{eq:potentialdz}
\end{equation}

A body placed at a position where the gradient of the effective potential is zero will not move from its initial state in the absence of perturbation. Each three body system has five such equilibrium points, known as Lagrange points, revealed by treating the system in the rotating frame. The collinear Lagrange points $L_1$, $L_2$, and $L_3$ can be found by series expansions of \cref{eq:potentialdx} and/or \cref{eq:potentialdy}, while $L_4$ and $L_5$ are found as the vertices of the equilateral triangle formed with the primaries as the vertices and the base of the triangle the line between the two primaries. $L_1$, $L_2$, $L_3$ are unstable equilibria \cite{koon2000}, whereas $L_4$ and $L_5$ are stable equilibria. Objects perturbed slightly away from $L_1$, $L_2$, $L_3$ will continue to move away from these points in forward time, whereas objects perturbed slightly away from $L_4$ \& $L_5$ will fall back towards these points in forward time. The stability of the equilibrium points is dependent on the so-called critical mass ratio, $\mu_{critical} = 0.0385$, which holds for any 3-body system. In systems described by $\mu < \mu_{critical}$, the equilateral equilibrium points $L_4$, $L_5$ are stable equilibria, and in systems described by $\mu > \mu_{critical}$, all of the Lagrange points are unstable equilibria \cite{brouke1968}. The systems considered in this work (Earth-Moon, Sun-Earth) are both characterized by mass parameters less than the critical mass ratio, with $\mu_{Earth,\ Moon} = 0.01215$ and $\mu_{Sun,\ Earth} = 3.00348E-6$, respectively. In the Solar System, all practical 3BPs are characterized by mass ratios below $\mu_{critical}$ \cite{koon2000}.

The Lagrangian of the system, defined as the difference between the system's kinetic and potential energy ($L(\bs{q},\bs{\dot{q}}) = T(\bs{\dot{q}})-V(\bs{q})$), where $\bs{q} = [x \, y\, z]$ is the position, is expanded in terms of the variables in the rotating CR3BP

\begin{equation}
L = \frac{1}{2}((\dot{x} - y)^2 + (\dot{y} - x)^2 + \dot{z}) - \Omega(x,y,z).
\label{eq:lagrangian}
\end{equation}

We can rewrite \cref{eq:lagrangian} by grouping terms relating to the point mass's velocity and terms relating to effect of viewing the system in a rotating reference frame in \cref{eq:lagrangian_rearranged}:

\begin{equation}
L = \frac{1}{2}((\dot{x}^2 + \dot{y}^2 + \dot{z}^2) +(x\dot{y} - y\dot{x})- \Omega(x,y,z).
\label{eq:lagrangian_rearranged}
\end {equation} 

For every state in a 3-body system, there is an associated constant of integration called the Jacobi integral or Jacobi constant that emerges from integrating the rate of change of potential energy with respect to time, defined in \cref{eq:jacobi_constant}.
This constant is the only conserved quantity in the CR3BP. The Jacobi constant reduces the system from a $4^{th}$ order system to a $3^{rd}$ order system; in $C(x,y,\dot{x},\dot{y})$, one of the 4 states $x,y,\dot{x}, \dot{y}$ can be determined from three of the states and $C$. The total energy of the point mass $m_3$ can be described in terms of the Jacobi constant as in \cref{eq:C2E}.

\begin{equation}
C = 2\Omega - (\dot{x}^2 + \dot{y}^2 + \dot{z}^2).
\label{eq:jacobi_constant}
\end{equation}

\begin{equation}
C = -2E.
\label{eq:C2E}
\end{equation}

We can define a manifold of constant $C$ corresponding to a manifold of constant energy that the point mass travels upon as \cref{eq:jacobi_manifold} \cite{koon2000}. These constant energy manifolds are level surfaces of the Jacobi constant in the CR3BP. Without energy added to or removed from $m_3$, $m_3$ is constrained to exist upon the 3-dimensional energy surface defined by its initial energy for all time in the absence of perturbations. Therefore there are smooth 3-dimensional manifolds embedded in the 4-dimensional configuration space. The stable Lagrange points are examples of 0-dimensional invariant manifolds \cite{koon1999}.

\begin{equation}
    J(C) = \{ (x,y,\dot{x},\dot{y}) \in \mathbb{R}^4 \ |\  J(x,y,\dot{x},\dot{y})=C \}.
\label{eq:jacobi_manifold}
\end{equation}

A manifold defined by $C$ is invariant, hence a body placed on a manifold defined by $C$ will stay upon that manifold for all time. In terms of trajectories in the 3BP, this corresponds to the point mass $m_3$ being characterized by the same constant value of $C$ at any point along its trajectory. We will exploit this property of invariant manifolds to mold geodesics along the manifold, where $C$ is necessarily constant, until a minimum energy geodesic is found in \cref{section_4}.

Projecting the manifold described by the Jacobi constant from the phase space onto the configuration space ($x$, $y$) leads to the description of Hill's regions, or regions in the configuration space where motion of $m_3$ is possible. The point mass $m_3$ can only move in regions where its kinetic energy is positive, or in regions where the Jacobi constant $C > 0$. Regions where the kinetic energy of the point mass $m_3$ is negative are known as the so-called \textit{forbidden regions}, since $m_3$ cannot physically exist in these regions. The boundary between Hill's region and the forbidden regions are known as the zero-velocity curves. Upon these curves, the energy of the point mass will be entirely potential energy, and it cannot pass beyond the curve into the forbidden region.

\section{Differential Geometry Background}
\label{section_3}

Our objective in this section is to introduce the necessary background for us to identify low-energy trajectories on an equipotential surface in the CR3BP by way of minimal geodesic curves. Minimal geodesic curves are the locally shortest paths upon a smooth surface \cite{chen2000}. As discussed in \cref{section_2}, the Jacobi constant $C$ can be used to define constant energy manifolds in the 3BP. A manifold is a surface that looks locally Euclidean. A smooth manifold is an infinitely differentiable manifold. The notion of lengths and angles on a surface are defined by a metric tensor (metric) on a manifold. In \cite{gessow2025} we encoded the dynamics of the 2BP into a Riemannian metric, where minimimizing geodesics on the surface described by this metric corresponded to minimal energy paths in the 2BP. A Riemannian metric is a metric tensor of the form in \cref{eq:riemannian_metric_def} with norm \cref{eq:riemannian_metric_norm_def} \cite{chen2000}.

\begin{equation}
R(x,y) := \alpha(x,y),
\label{eq:riemannian_metric_def}
\end{equation}

\begin{equation}
||x|| = \sqrt{\alpha(x,x)}.
\label{eq:riemannian_metric_norm_def} \end{equation}

The dynamics of the CR3BP cannot be expressed with a Reimannian metric, since a Reimannian metric has tangent norms defined by inner products. The effect of viewing the CR3BP in the rotating frame introduces position-velocity product terms that cannot be rearranged into an inner product \cite{chen2000}. To fully capture the dynamics of the CR3BP we employ a Randers metric. A Randers metric is a type of Finsler metric, where the definition of tangent norms is relaxed from being strictly inner products. A Randers metric is written as the sum of a Riemannian metric with a vector-value mapping, $\beta(x,x)$ as in \cref{eq:randers_metric_def} with norm \cref{eq:randers_metric_norm_def} \cite{chen2000}.

\begin{equation}
F(x,y) := \alpha(x,y) + \beta(x,y),
\label{eq:randers_metric_def}
\end{equation}

\begin{equation}
||(x,y)|| = \sqrt{\alpha(x,x)} + \beta(x,x).
\label{eq:randers_metric_norm_def}
\end{equation}

The addition of the $\beta(x,x)$ term in the Randers-type metric allows us to incorporate the terms present in the Lagrangian of the 3-body system describing the rotation of the frame. The orbit identification framework we develop identifies the shortest paths between two points in the CR3BP where length is analogous to energy; in other words, we are identifying natural paths a point mass will take through the gravitational potential space in the absence of propulsive maneuvers or outside perturbations. In this work, we consider low-energy trajectories of the point mass $m_3$ to be analogous to minimum geodesics on a surface, as elaborated in \cite{poincare1905}. Closed geodesics are analogous to periodic trajectories (orbits) in the CR3BP.

To ensure that the geodesics we find represent physically admissible trajectories in the CR3BP, we must first define an appropriate metric tensor that encodes the dynamics of the CR3BP. Each solution of a problem in the CR3BP, and, more generally, of a conservative mechanical system, is an extremum of the Lagrangian action functional.  The Jacobi-Maupertuis principle, or the principle of least action with a fixed energy, is stated as follows:
"... to go from one point to another, a material molecule, taken away from the action of any force, but constrained to move on a surface, will follow the geodesic line, i.e. the shortest path." \cite{poincare1896}. Although geodesics represent the minimum length paths, it follows that to find a geodesic, one must minimize a function representing the length of a curve. The length and the energy of the curve are related as shown below, so finding the minimum energy curve is equivalent to finding the minimum length curve in our formulation. We evaluate the energy function at N points along the function. Time is not an explicit variable in the expression of the Lagrangian of the system in the rotating frame -- the Lagrangian is solely a function of the positions and velocities of $m_3$. As such, we can fully describe the point mass's motion as the evolution of a curve over space. Given only an initial state and a final position the lowest energy trajectory through the 3-body system can be found. Other paths between the initial and final position will have differing values of $C$, but since a point mass with a set value of $C$ cannot be pushed to a different energy manifold described by a different value of $C$ unless it receives some energy from an outside source, these other trajectories cannot be feasible.

\begin{theorem}
  Let the Lagrangian of a mechanical system with configuration coordinates $\bs{q}$ be defined as
  \[
    L\bigl(\bs{q},\dot{\bs{q}} \bigr)
    = \frac12\,\dot{\bs{q}}^{\top}\,\mathcal{Q}(\bs{q})\,\dot{\bs{q}}
      -V(\bs{q}),
  \]
  where $\mathcal{Q}$ is the mass tensor and $V$ is the potential function. 
  For a fixed energy, $E$, the trajectories of this Lagrangian system coincide with the geodesics of the Jacobi metric, $\mathcal{G}(\bs{q}) = 2\,(E - V(\bs{q}))\,\mathcal{Q}(\bs{q})$.
\label{thm:lagrangian}
\end{theorem}

\begin{proof}
The time-independent natural Lagrangian of the 3rd body in the 3-body system in the rotating frame is defined as potential energy subtracted from kinetic energy.

\[
L\bigl(x,\dot{x}, y,\dot{y},z,\dot{z}\bigr)
= \frac12 \bigl((\dot{x}-y)^2+(\dot{y}+x)^2+\dot{z}^2\bigr)-U(x,y,z).
\]

Regroup to organize terms dependent on position \& velocity together.

\[
L\bigl(x,\dot{x}, y,\dot{y},z,\dot{z}\bigr) = \frac12 \bigl(\dot{x}^2+\dot{y}^2+\dot{z}^2\bigr) + \frac12(-2\dot{x}y+y^2+2x\dot{y}+x^2)-U(x,y,z).
\]

In matrix form,
\[
L\bigl(x,\dot{x}, y,\dot{y},z,\dot{z}\bigr) = \frac12
\begin{bmatrix}
\dot{x}\\ \dot{y}\\ \dot{z} 
\end{bmatrix}^{\top}
\underbrace{
\begin{bmatrix}
1 & 0 & 0\\
0 & 1 & 0\\
0 & 0 & 1\\
\end{bmatrix}}_{Q}
\begin{bmatrix}
\dot{x}\\ \dot{y}\\ \dot{z} 
\end{bmatrix}
+
\frac12
\begin{bmatrix}
\dot{x}\\ \dot{y}\\ \dot{z} 
\end{bmatrix}^{\top}
\underbrace{
\begin{bmatrix}
0 & -2 & 0\\
2 & 0 & 0\\
0 & 0 & 0\\
\end{bmatrix}}_{A}
\begin{bmatrix}
x\\ y\\ z 
\end{bmatrix}
+
\frac12
\begin{bmatrix}
x\\ y\\ z 
\end{bmatrix}^{\top}
\underbrace{
\begin{bmatrix}
1 & 0 & 0\\
0 & 1 & 0\\
0 & 0 & 0\\
\end{bmatrix}}_{B}
\begin{bmatrix}
x\\ y\\ z 
\end{bmatrix}
-U(x,y,z).
\]

In terms of the conjugate $\bs{q}$, the Lagrangian is as follows:
\[
L\bigl(\bs{q},\dot{\bs{q}} \bigr)
= \frac12\,\dot{\bs{q}}^{\top}\,\mathcal{Q}\,\dot{\bs{q}}
  +\frac12\dot{\bs{q}}^{\top}\bs{A}\bs{q} 
  +\frac12\bs{q}^{\top}\bs{B}\bs{q}
  -U(\bs{q}),
\]

Fold $\frac12\bs{q}^{\top}\bs{B}\bs{q}$ into $U(\bs{q})$ since they are both in terms of $\bs{q}$:  
\[
L\bigl(\bs{q},\dot{\bs{q}} \bigr)
= \frac12\,\dot{\bs{q}}^{\top}\,\mathcal{Q}\dot{\bs{q}}
  +\frac12\dot{\bs{q}}^{\top}\bs{A}\bs{q}
  -U(\bs{q}).
\]

The standard action is defined as the time integral of the Lagrangian of the system along a path from initial time $t_0$ to final time $t_f$.
\[
S
= \int_{t_0}^{t_f} L\bigl(\bs{q}(t),\dot{\bs{q}}(t)\bigr)dt
= \int_{t_0}^{t_f} \Bigl(\frac{1}{2}\dot{\bs{q}}^{\top}\,\mathcal{Q}\dot{\bs{q}}
  +\frac{1}{2}\dot{\bs{q}}^{\top}\bs{A}\bs{q}
  - U(\bs{q})\Bigr)dt.
\]

By the Legendre transform,
\[
\bs{\mathfrak{p}}
= \frac{\partial L}{\partial \dot{\bs{q}}}
= \mathcal{Q}\,\dot{\bs{q}}
+ \frac12\bs{A}\bs{q},
\]

the Hamiltonian becomes
\[
H\bigl(\bs{q},\bs{\mathfrak{p}}\bigr)
= \bs{\mathfrak{p}}^{\top}\dot{\bs{q}} - L(\bs q,\dot{\bs q})
= \tfrac12\,\dot{\bs q}^{\top}\,\mathcal{Q}(\bs{q})\,\dot{\bs q} + U(\bs q),
\]

which is constant for a fixed energy level $E$.

Hence
\[
L(\bs{\mathfrak{p}},\dot{\bs q}) = \bs{\mathfrak{p}}^{\top}\dot{\bs q} - E
\quad\Longrightarrow\quad
S = \int_{t_0}^{t_f}\bigl(\bs{\mathfrak{p}}^{\top}\dot{\bs q} - E\bigr)\,dt.
\]

Dropping the constant term $-E(t_f - t_0)$, we get the abbreviated action
\[
S_{\mathrm{abbr}}
= \int_{t_0}^{t_f}\bs{\mathfrak{p}}^{\top}\dot{\bs q}\,dt
= \int_{p_0}^{p_f}\bs{\mathfrak{p}}^{\top}\,d\bs q,
= \int_{p_0}^{p_f}(\mathcal{Q}\dot{\bs{q}}+\frac12A\bs{q})^{\top}\ d\bs q
= \int_{p_0}^{p_f}\dot{\bs{q}}\mathcal{Q}d\bs q
+ \frac12\int_{p_0}^{p_f}\bs{q}^{\top}A\, d\bs q,
\]

since $d\bs q = \dot{\bs q}\,dt$.

By energy conservation,
\[
\dot{\bs q}^{\top}\,\mathcal{Q}\,\dot{\bs q} = 2(E - U(\bs q)),
\]

so
\[
\bs{\mathfrak{p}}^{\top}\,d \bs q
= \dot{\bs q}^{\top}\,\mathcal{Q}\,\dot{\bs q}\,dt
= \sqrt{\dot{\bs q}^{\top}\mathcal{Q}\dot{\bs q}}
  \sqrt{2(E - U(\bs q))}\,dt.
\]

Re-parameterize the curve by $s\in[0,1]$ so that
\[
\bs q(0)=\bs p_0,\quad \bs q(1)=\bs p_f,\quad
\bs q_s=\frac{d\bs q}{ds}(s),\quad
d\bs q=\bs q_s(s)\,ds.
\]

Thus
\[
S_{\mathrm{abbr}}
= \int_{\bs p_0}^{\bs p_f}\bs{\mathfrak{p}}^{\top}\,d\bs q
= \int_{0}^{1}\bs q_s(s)^{\top}\,\mathcal{Q} \bs q_s(s)ds
= \int_{0}^{1}
  \sqrt{\bs q_s(s)^{\top}\,\mathcal{Q}(\bs q)\,\bs q_s(s)}
  \sqrt{2(E - U(\bs q(s)))}ds.
\]

Finally, looking at the Jacobi metric
\[
\mathcal{G}(\bs q) = 2\,(E - U(\bs q))\,\mathcal{Q},
\]

The length functional for metric $\mathcal{G}$ is then
\[
S_{\mathrm{abbr}}
= \int_{0}^{1} \sqrt{\bs q_s(s)^{\top}\,\mathcal{G}(\bs q(s))\, \bs q_s(s)}ds + \frac12\bs{q}^{\top}A^{\top}\bs q_s(s),
\]

Because geodesics minimize this functional, they are fixed-energy trajectories of the original system. Minimizing length is therefore the same as minimizing energy 
\label{proof}
\end{proof}

\section{Algorithm}
\label{section_4}

We approach the problem of identifying a trajectory of the dynamics as an extremization of the action functional. Each trajectory is described by its initial position $\bs{q}_0$ and energy, which is found either from the value of the Jacobi constant $C$ or by calculation from the relation between position, velocity, and $C$ as in \cref{eq:jacobi_constant}. The only other piece of information provided to the solver is the desired final position $\bs{q}_f$.

We use gradient descent to identify the trajectories that minimize the function describing the energy of $m_3$ to identify the  minimum energy paths through the system, though any other minimization procedure would work just as well. The functional we aim to minimize is

\begin{equation}
S_{abbr}
= \int_{0}^{1} \sqrt{\bs q_s(s)^{T}\, G(\bs q)\, \bs q_s(s)}ds 
+ \frac12\bs{q_s}(s)^{T}A^{T}\bs q_s(s) ds,
\label{eq:functional}
\end{equation}

where 
\begin{equation}
G
:= 2(E - \Omega(\bs q))Q^T(\bs q(s))\ = 2\Omega - C,
\end{equation}

and $A$ is a matrix of coefficients on the terms describing the product of the position and velocity terms.

\begin{equation}
A = 
\begin{bmatrix}
0 & -2 & 0\\
2 & 0 & 0\\
0 & 0 & 0\\
\end{bmatrix}.
\end{equation}

We initialize a geodesic and minimize the length/energy functional via a Limited-Memory BFGS (L-BFGS-B scheme) from \texttt{scipy.minimize} \cite{liu1989}. Since length, correspondingly energy, of a curve is an intrinsic property of the curve that is independent of the curve's parametrization, one is free to choose how to parametrize the geodesic. We choose to parametrize the geodesic as a sequence of $N$ nodes between the initial and final positions, as in \cref{eq:nodes}. The integral in \cref{eq:functional} is numerically integrated as in \cref{eq:functional_discrete}. $\bs{q}_{init}$ is continuously deformed into the lowest energy path $\bs{q}_{opt}$ via \cref{alg:myalg1}. Because the Jacobi constant $C$ is constant over a trajectory, the final trajectory's magnitude of velocity can be found from the relation between position, velocity, and the Jacobi constant $C$.

\begin{equation}
    \bs{q}_{init} = \bigr[q_0, q_1 ... q_N\bigl].
    \label{eq:nodes}
\end{equation}

The discrete action functional is as follows

\begin{equation}
    S = \sum_k[\sqrt{G_k}||\Delta q_k ||+\frac{1}{2}A(q_{k+\frac{1}{2})}\cdot\Delta q_k],
    \label{eq:functional_discrete}
\end{equation}

\begin{equation}
    \Delta q_k = q_{k+1} - q_k,
\end{equation}

\begin{equation}
    G_k = 2\Omega(\bs{q}_{k+\frac12})-C.
\end{equation}

The midpoint $q_{k+\frac12}$ is defined as

\begin{equation}
    q_{k+\frac12}=\frac{|q_k + q_{k+1}|}{2}.    
\end{equation}

The gradient of the discrete action functional is

\begin{equation}
  \begin{aligned}
    \nabla S = & \frac{||\Delta q_{m-1} ||}{2\sqrt{G_{m-1}}}\nabla\Omega_{m-\frac12} + \sqrt{G_{m-1}}\frac{||\Delta q_{m-1} ||}{q_{m-1}}
    +\frac{||\Delta q_m ||}{2\sqrt{G_{m}}}\nabla\Omega_{m+\frac12} - \sqrt{G_{m}}\frac{||\Delta q_{m} ||}{q_{m}}\\
    & + \frac14J_A^{\top}\Delta q_{m-1} + \frac12A_{m-\frac12} 
    + \frac14J_A^{\top}\Delta q_{m} - \frac12A_{m+\frac12}.
\end{aligned}  
\end{equation}

At every segment of the trajectory, the constant $C$ constraint is enforced

\begin{equation}
    C = 2\Omega - ||v||^2.
\end{equation}

\begin{algorithm}[h!]
\caption{Geodesic Minimization in the CR3BP with L-BFGS}
\label{alg:myalg1}

\KwIn{$\bs{q}_0, \bs{q}_f, C, S, \nabla S$, $N$}  
\KwOut{$\bs{q_{opt}}$}

\SetAlgoLined    

$\bs{X}_\text{init} \gets \texttt{init\_path}(\bs{q}_0, \bs{q}_1, N, C)$\\

\While{$|\nabla S(\bs{X})| > \text{tol}$ \textbf{and} $\text{iter} < \text{maxiter}$}
        { 
        $\texttt{scipy.minimize}(\bs{X}, s, \nabla S)$
        } 
\Return{$\mathbf{q}_{\mathrm{opt}}$}
\end{algorithm}

\begin{figure}[!ht]
\centering
    \includegraphics[width=0.5\textwidth, scale = 0.25, trim={0 0 0 0}]{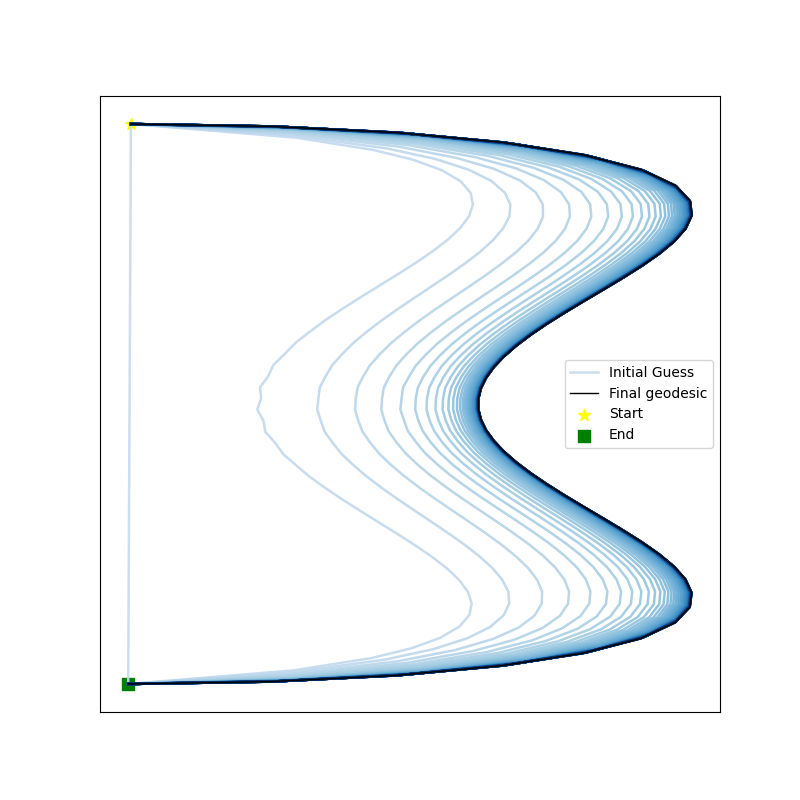} 
    \caption{Gradual deformation of convergence of geodesic, from high gradient (light colors) to low gradient (dark colors) converging to a planar Lypaunov orbit (in black).}
    \label{fig:geodesic_deformation}
\end{figure}

The initial guess of the geodesic must be initialized inside Hill's region (regions where it is possible for the point mass to exist). If the initial geodesic is not a feasible path within the system, no other path it can be deformed to along the same energy level will also be a feasible path within the system, and the solver will correspondingly not be able to find a path through the system. If straight line initializations fall outside Hill's region, the solver attempts an arced initialization, and vice-versa. The initial curve also needs to be created within the same homotopy class as the final curve; in other words, with the same general curvature as the final curve.
The cartoon in \cref{fig:geodesic_deformation} illustrates how the minimization process gradually moves the nodes along the gradient until they reach the locations where the cost function \cref{eq:functional} is minimized. The path drawn through all the consecutive nodes is then a the lowest-energy path through the system for the given initial conditions.

\section{Results}
\label{section_5}

The geodesic solver's ability to identify low-energy paths through a system modeled by the CR3BP is benchmarked against portions of known periodic orbits whose initial conditions are found from NASA JPL's Three-Body Periodic Orbit Catalog, accessible at \url{https://ssd.jpl.nasa.gov/tools/periodic_orbits.html}, which are found using a multiple shooting differential correction algorithm detailed in \cite{giorgini1996,vaquero2018}. We additionally use initial conditions reported in the literature \cite{brouke1968,grebow2006,ross2025}. From these initial conditions, we integrate the CR3BP equations of motion forward in time using a $4^{th}$ order Runge-Kutta numerical integration scheme. We report accuracy as RMS error in position between nodes over the length of the trajectory and report the absolute maximum nodal difference in position. 

We decided to benchmark this solver against well-known periodic low-energy trajectories because, as discussed in \cref{section_4}, this trajectory identification framework requires both initial and final points to be in the same manifold of constant energy. Periodic low-energy trajectories are guaranteed to not fall outside of energetically feasible regions, and since they are low-energy (meaning that no $\Delta V$ is imparted to them, and no energy is lost to outside perturbations), a point mass at any position along the trajectory will remain on the same energy level (a manifold described by the constant $C$, similar to how a point mass on a geodesic on an invariant manifold will not leave the manifold it starts on). In addition to comparing to portions of periodic orbits, we also  demonstrate the geodesic solver's utility in identifying low energy paths in 3-body systems of interest in comparison to as-flown trajectories from relevant missions in the Earth-Moon 3BP. In the Earth-Moon system, the CR3BP is a good approximation of the actual dynamics; the plane of the Moon's orbit is inclined to the ecliptic plane by $5^{\circ}$ and the eccentricities of the Moon and Earth's orbits are 0.055 and 0.017, respectively

Initial conditions of periodic orbits are reported as the tuple $x, \dot{x}=0, y=0, \dot{y}$ or as the tuple $x, C$ where $\dot{x}, y$ are assumed 0 and $\dot{y}$ can be found from the Jacobi constant relation. The errors are reported in non-dimensional units in \cref{tab:lyapunov_accuracy}. To convert from non-dimensional to dimensional length units, multiply the non-dimensional length by the characteristic length of the system; for instance, in the Earth-Moon system $l^*_{EM} = 384,400$ km.

From JPL's Three-Body Periodic Orbit Catalig, one example per libration point per orbit family are chosen as representative orbits to benchmark our method against. We tested against Lyapunov libration point orbits, orbits about a libration point entirely in the plane of the primary bodies, as well as Halo libration point orbits, orbits in three dimensions that appear to trace a "halo" "above" the libration point that is in the plane of the primary bodies. To benchmark our trajectory generation algorithm, we take half a period of these orbits, propagate the initial conditions forward in time to find the position of the point mass $m_3$ after half a period, then use our geodesic solver to determine the least energy path between the initial and final points, which we expect to be the orbit's trajectory. We show that our solver finds a trajectory that matches the actual trajectory to within $0.1\%$ in position.

\subsection{Lyapunov Orbits}
\label{sec:Lyapunov}
\begin{figure}
    \begin{subfigure}{.45\textwidth}
         \centering
         \includegraphics[height=.28\textheight, trim={120 60 50 0},clip]{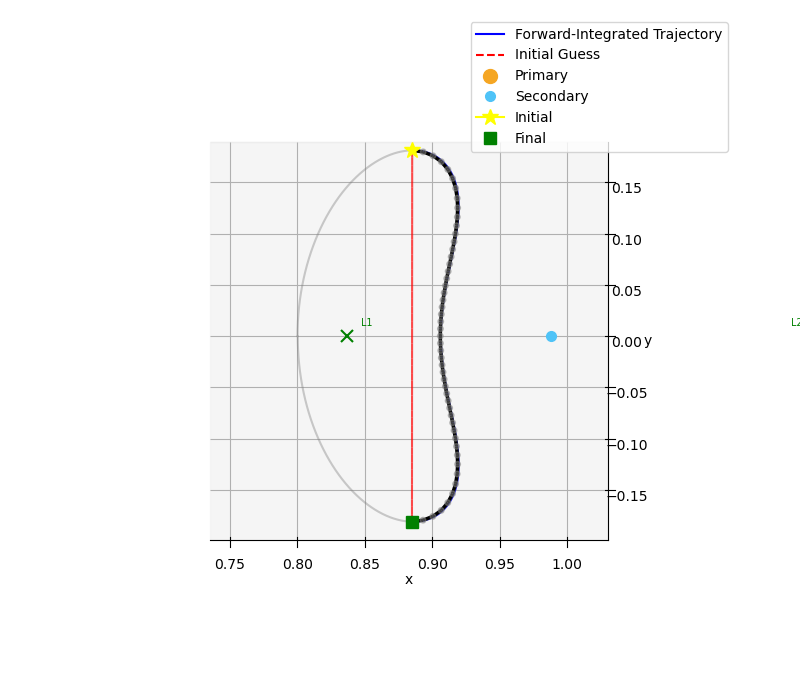}
         \caption{Portion of Lyapunov orbit clockwise about $L_1$.}
         \label{fig:lyapunov_l1}
     \end{subfigure}
     \hfill{}
     \begin{subfigure}{.45\textwidth}
         \centering
         \includegraphics[height=.28\textheight, trim={120 60 50 0}, clip]{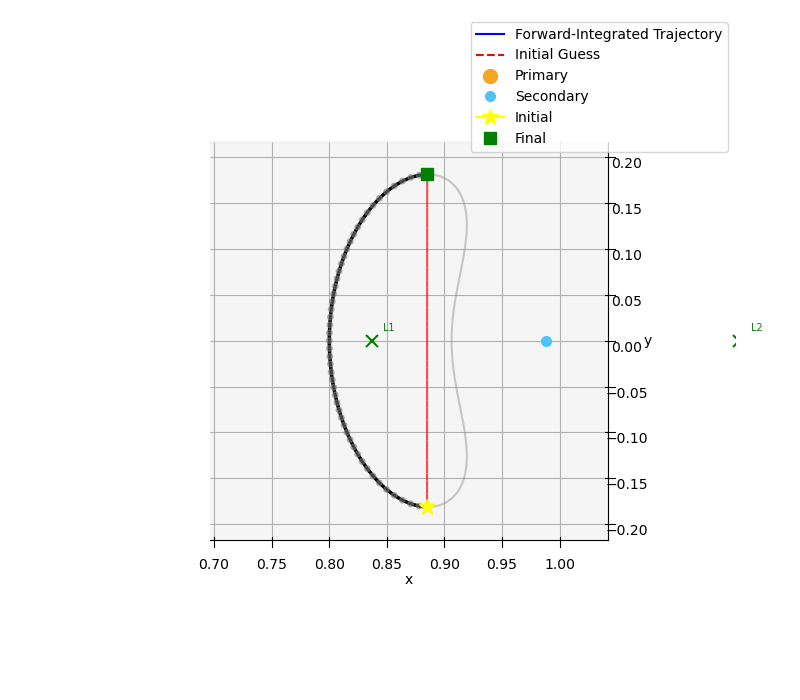}
         \caption{Portion of Lyapunov orbit clockwise about $L_1$.}
         \label{fig:lyapunov_l1_2}
     \end{subfigure}
     \vfill{}
     \begin{subfigure}{.45\textwidth}
         \centering
         \includegraphics[height=.28\textheight, trim={120 60 50 0},clip]{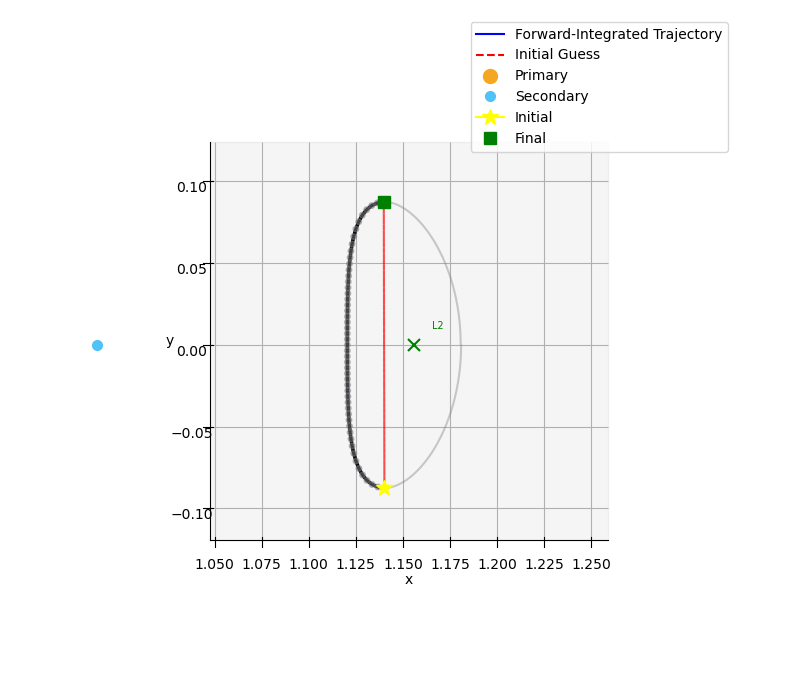}
         \caption{Portion of Lyapunov orbit counter-clockwise about $L_2$.}
         \label{fig:lyapunov_l2}
     \end{subfigure}
     \hfill{}
     \begin{subfigure}{.45\textwidth}
         \centering
         \includegraphics[height=.28\textheight, trim={120 60 50 0},clip]{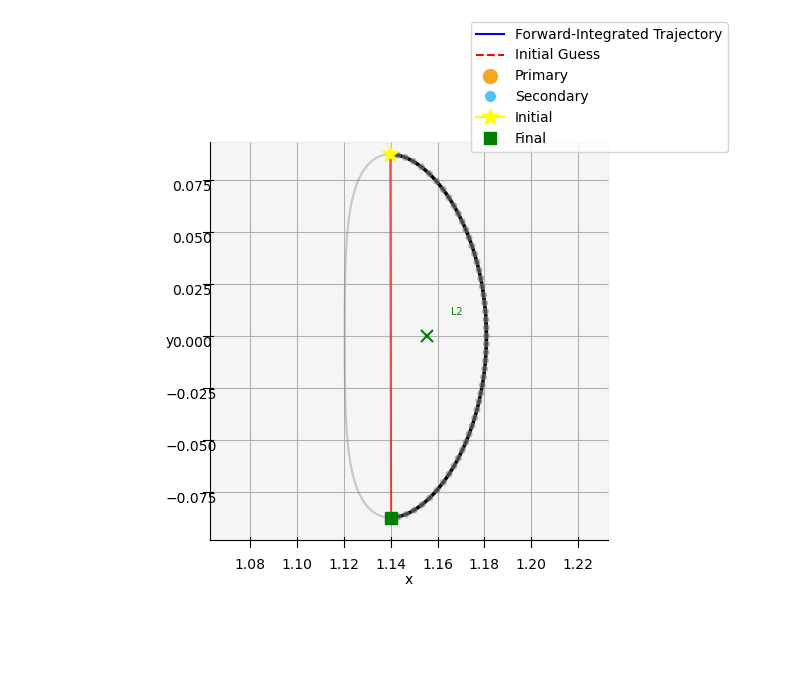}
         \caption{Portion of Lyapunov orbit counter-clockwise about $L_2$.}
         \label{fig:lyapunov_l2_2}
     \end{subfigure}
     \vfill{}
     \begin{subfigure}{.45\textwidth}
         \centering
         \includegraphics[height=.28\textheight, trim={120 60 50 0},clip]{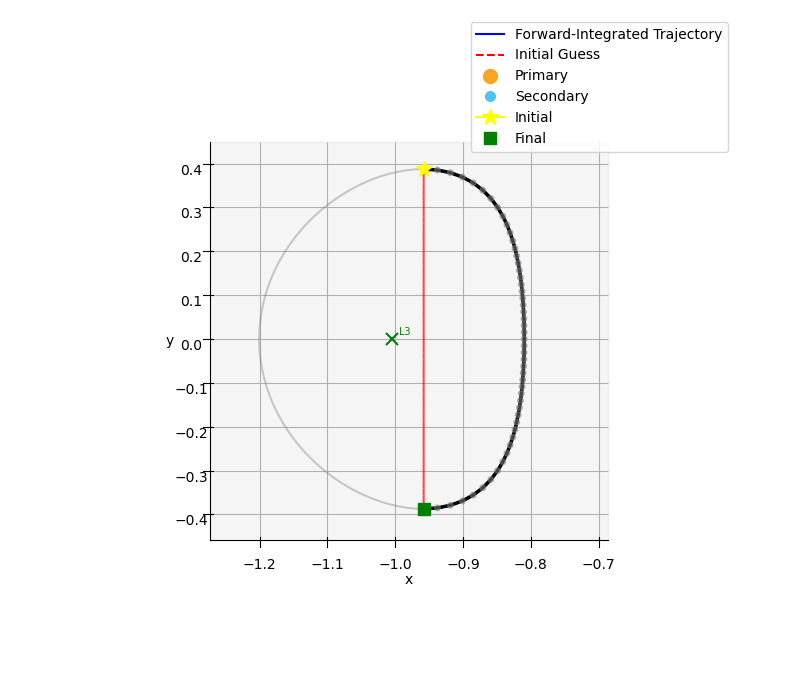}
         \caption{Portion of Lyapunov orbit clockwise about $L_3$.}
         \label{fig:lyapunov_l3}
     \end{subfigure}
     \hfill{}
     \begin{subfigure}{.45\textwidth}
         \centering
         \includegraphics[height=.28\textheight, trim={120 60 50 0},clip]{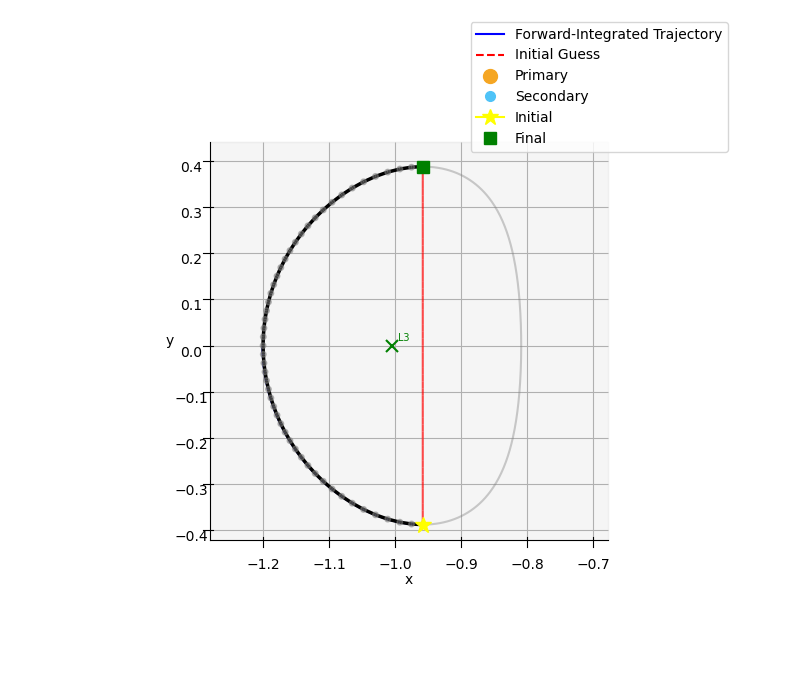}
         \caption{Portion of Lyapunov clockwise about $L_3$.}
         \label{fig:lyapunov_l3_2}
     \end{subfigure}
     \caption{Portions of Lyapunov orbits about $L_1$, $L_2$, \& $L_3$ found by the geodesic solver.}
     \label{fig:lyapunovs}
\end{figure}

First, we restrict ourselves to the planar case and consider Lyapunov orbits --- orbits about $L_1$, $L_2$, \& $L_3$ that are entirely in the plane of the two primary bodies. The mass ratio chosen for the 3-body system was the mass ratio of the Earth-Moon system, $\mu = 0.01215$. The initial conditions are reported with the $L_1$ and $L_3$ Lyapunov orbits clockwise about $L_1$ and $L_3$, respectively, and the $L_2$ Lyapunov orbit counterclockwise about $L_2$. To determine the start and end points of the geodesic, the trajectory is first propagated forward in time one period. Then, positions half a period away from each other are chosen as $\bs{q}_0$ and $\bs{q}_f$. The geodesic is plotted in black on top of the forward-propagated periodic orbit in light grey. In \cref{fig:lyapunovs}, the half-period of the periodic orbit the geodesic is being compared to is plotted in dark blue; however, the blue curve is generally not visible due to the geodesic entirely covering the reference trajectory.

The initial conditions for the geodesics found as portions of the planar Lyapunov orbits about $L_1$, $L_2$, and $L_3$ plotted in \cref{fig:lyapunov_l1}, \cref{fig:lyapunov_l2}, and \cref{fig:lyapunov_l3}, respectively, are given in \cref{tab:lyapunov_ic}. The variable T is the period of the orbit in non-dimensional time. The accuracy of each geodesic, reported as RMS error in position from each node of the forward-integrated trajectory to the nodes from the geodesic, is reported in \cref{tab:lyapunov_accuracy}. The maximum error is also reported, also in non-dimensional units. The parameters the solver was run with are detailed in \cref{tab:lyapunov_param}. Both halves of the planar Lyapunov orbits can be found, depending on where the starting conditions are at, shown side-by-side in \cref{fig:lyapunovs}. Recall that only the initial point $\bs{q}_0$, the final point $\bs{q}_f$, and $C$ (which determines the energy, and the the manifold the curve lives upon) are used to generate the initial curve seeding the solver. There is no further information about directionality given to the solver.

Compare the geodesics found between \cref{fig:lyapunov_l1} and \cref{fig:lyapunov_l1_2}. Note that in \cref{fig:lyapunov_l1}, the initial point, denoted by the yellow star, is above the x-axis while the final point, denoted by the green square, is below the x-axis. In \cref{fig:lyapunov_l1_2}, the initial point is below the x-axis while the final point is above the x-axis. Both guesses of the initial curves were initialized with the same energy value -- the only difference between the two is the ordering of the initial and final points. Notably, the minimal geodesics found after the minimization procedure follow the natural directionality of the orbit. With the initial conditions used to initialize the geodesic in \cref{fig:lyapunov_l1}, the solver did not find the reverse path (\cref{fig:lyapunov_l1_2}) because this path would require a reversal in the orbit direction, which is highly energetically inefficient.

\begin{table}[ht!]
\centering
    \begin{tabular}{l | r |r| r}
    Parameter & $L_1$ & $L_2$ & $L_3$ \\
    \hline
    $x_0$ & $0.80012$ & $1.18089$ & $-1.20072$\\
    $y_0$ & $-2.53437 \times 10^{-27}$ & $-2.54449 \times 10^{-26}$ & $2.87593 \times 10^{-24}$\\
    $z_0$ & $-2.39644\times 10^{-33}$ & $1.02950\times 10^{-4}$ & $1.450275\times 10^{-22}$\\
    $\dot{x}_0$ & $-5.37663\times 10^{-15}$ & $3.37653E\times 10^{-15}$ & $4.04768\times 10^{-13}$ \\
    $\dot{y}_0$ & $0.35662$ & $-0.155856$ & $0.379608$ \\
    $\dot{z}_0$ & $-1.12365\times 10^{-31}$ & $5.52638\times 10^{-18}$ & $-1.10680\times 10^{-22}$ \\
    $C$ & 3.07477 & 3.15211 & 2.97098 \\
    $T$ & 3.31870 & 3.41553 & 6.219828\\
    \end{tabular}
\caption{Initial Conditions used for planar Lyapunov orbits about $L_1$, $L_2$, \& $L_3$.}
\label{tab:lyapunov_ic}
\end{table}

\clearpage

\begin{table}[ht!]
\centering
    \begin{tabular}{l r r}
    Lagrange Point & RMS Error & Max Error (Absolute)\\
    \hline
    $L_1$ & $1.94620 \times 10^{-4}$ & $5.11897 \times 10^{-3}$\\
    $L_2$ & $2.84734 \times 10^{-4}$ & $6.25325 \times 10^{-4}$\\
    $L_3$ & $1.03436 \times 10^{-4}$ & $2.33636 \times 10^{-4}$\\
    \end{tabular}
\caption{RMS Accuracy of geodesics found about planar Lyapunov points in an Earth-Moon-like system.}
\label{tab:lyapunov_accuracy}
\end{table}

\begin{table}[ht!]
    \centering
    \begin{tabular}{l | r r}
    Lagrange Point & No. of Nodes (N)  & Runtime (s)\\
    \hline
    $L_1$ & 50 &  0.24845\\
    $L_2$ & 50 &  0.24903\\
    $L_3$ & 50 &  0.47600\\
    \end{tabular}
\caption{Runtime parameters of geodesic solver run on planar Lyapunov orbits.}
\label{tab:lyapunov_param}
\end{table}

\subsection{Halo Orbits}
Extending from two dimensions to three, this section considers so-called "halo orbits", unstable periodic orbits extensively studied by in \cite{farquhar1968}. Their name derives from the "halos" above the collinear Lagrange points their motion traces in three dimensions. Only northern Halos (on the same side of the x-axis as $L_4$) are considered, as southern Halos (on the same size of the x-axis as $L_5$) are almost identical to northern Halos, just reflected about the x-axis.

\begin{table}[ht!]
\centering
    \begin{tabular}{l | r}
    Parameter & $L_2$  \\
    \hline
    $x_0$ & $1.17405$ \\
    $y_0$ & $1.46162 \times 10^{-28}$\\
    $z_0$ & $7.69095\times 10^{-2}$\\
    $\dot{x}_0$ & $-2.77461\times 10^{-15}$\\
    $\dot{y}_0$ & $-0.18280$  \\
    $\dot{z}_0$ & $1.48095\times 10^{-14}$ \\
    $C$ & 3.12768\\
    $T$ & 3.36539\\
    \end{tabular}
\caption{Initial Conditions used for halo orbit about $L_2$.}
\label{tab:halo_ic}
\end{table}

\begin{table}[ht!]
\centering
    \begin{tabular}{l r r}
    Lagrange Point & RMS Error & Max Error (Absolute)\\
    \hline
    $L_2$ & $4.09170 \times 10^{-4}$ & $1.04620 \times 10^{-3}$\\
    \end{tabular}
\caption{RMS Accuracy of geodesics against comparison Halo orbit about $L_2$.}
\label{tab:halo_accuracy}
\end{table}

\begin{table}[ht!]
    \centering
    \begin{tabular}{l | r r}
    Lagrange Point & No. of Nodes (N)  & Runtime (s)\\
    \hline
    $L_2$ & 50 &  0.22073\\
    \end{tabular}
\caption{Runtime parameters of geodesic solver run on halo orbit.}
\label{tab:halo_param}
\end{table}

\begin{figure}
    \begin{subfigure}{.45\textwidth}
         \centering
         \includegraphics[height=.3\textheight, trim={0 0 0 0},clip]{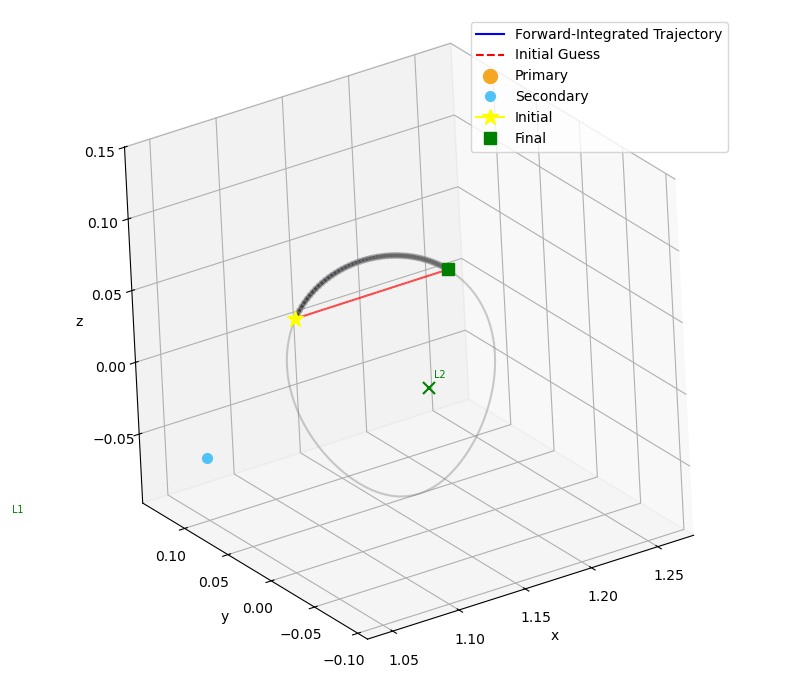}
         \caption{Portion of Halo orbit clockwise over $L_2$.}
         \label{fig:halo_l1}
     \end{subfigure}
     \hfill{}
     \begin{subfigure}{.45\textwidth}
         \centering
         \includegraphics[height=.3\textheight, trim={0 0 0 0}, clip]{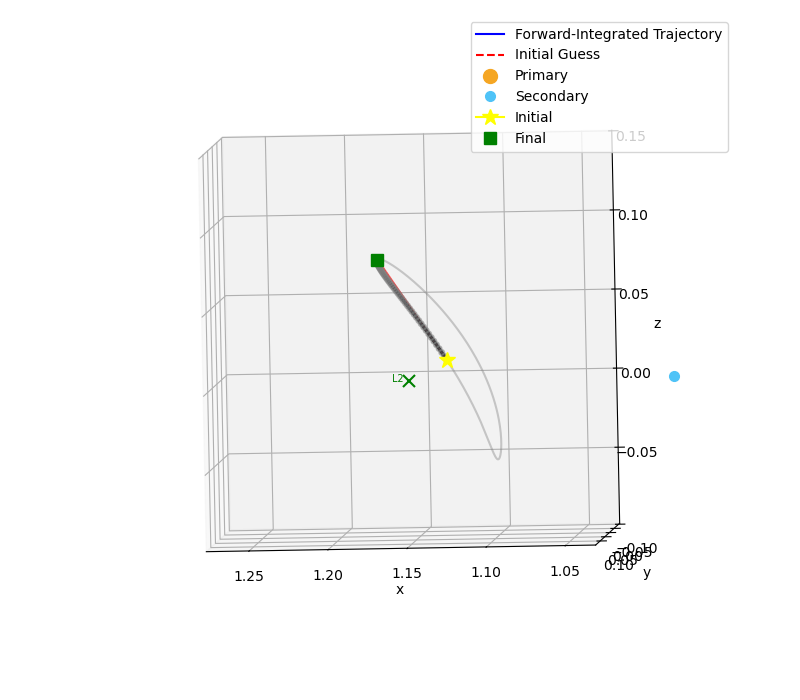}
         \caption{Side view.}
         \label{fig:halo_l1_2}
     \end{subfigure}
     \caption{Portions of Halo orbits about $L_2$ found by the geodesic solver.}
     \label{fig:halos}
\end{figure}

\ 
\

\subsection{Artemis II}
NASA's 2026 Artemis II mission around the Moon utilized a free-return trajectory, modeled after the Earth-Moon periodic trajectory found by Arenstorf in \cite{arenstorf1963}. A cislunar free-return trajectory is designed in such a way that the spacecraft can loop around the Moon once, then return to Earth without significant propulsive maneuvers (in reality, a few propulsive correction maneuvers are required). Trajectory data from Artemis II is publicly available from the JPL Horizons system, \url{https://ssd.jpl.nasa.gov/horizons}, or from the Artemis II mission webpage. The coordinates are reported in the J2000 coordinate system and are converted to the non-dimensional coordinate system of the Earth-Moon or Sun-Earth 3BP according to the transformations given in \cite{folta2022}. We compare against only the free-return portion of the trajectory since this portion of the trajectory should (in theory) have no change in energy. In reality, Artemis II performed three correction burns during its cislunar transit. The error between our solver and the as-flown trajectory can be attributed to these propulsive maneuvers, as well as environmental effects on the spacecraft.

\begin{figure}[ht!]
\begin{subfigure}{.45\textwidth}
         \centering
        \includegraphics[height=.3\textheight, trim={0 0 0 0},clip]{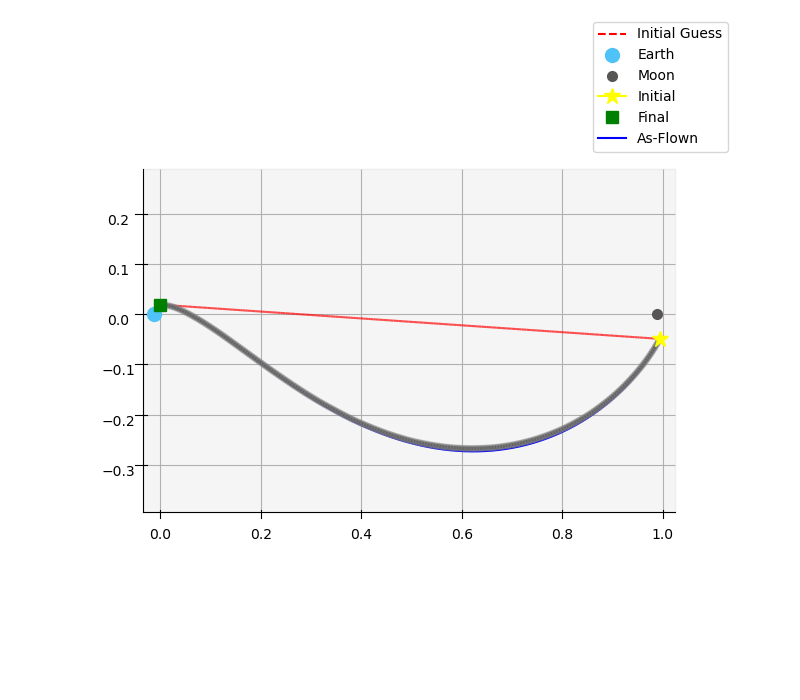}
         \caption{Planar projection of geodesic replicating Artemis II's trajectory.}
         \label{fig:artemis_ii_1}
     \end{subfigure}
     \hfill{}
     \begin{subfigure}{.45\textwidth}
         \centering
         \includegraphics[height=.3\textheight, trim={0 0 0 0}, clip]{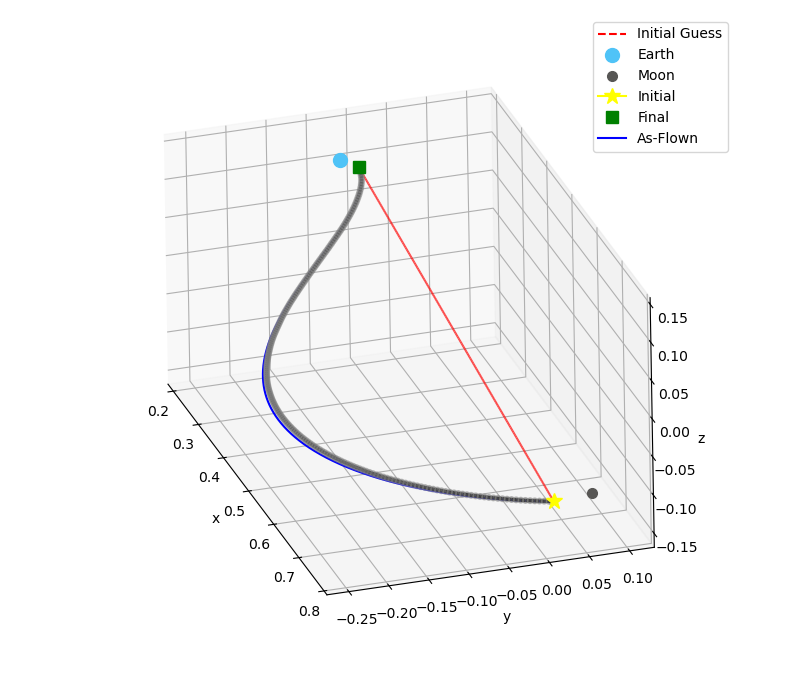}
         \caption{Side view of geodesic replicating Artemis II's trajectory.}
         \label{fig:artemis_ii_2}
     \end{subfigure}
      \caption{Views of geodesic converging to the as-flown trajectory of Artemis II.}
     \label{fig:artemis_ii}
\end{figure}

\begin{table}[ht!]
\centering
    \begin{tabular}{l r r}
    Trajectory & RMS Error & Max Error (Absolute)\\
    \hline
    Artemis II & 4.69931E-3 & 6.20715E-3\\
    \end{tabular}
\caption{RMS Accuracy of geodesic recreating Artemis II's as-flown trajectory.}
\label{tab:artemis_accuracy}
\end{table}

\section{Conclusion}
\label{section_6}

We have developed a framework combining concepts from analytic geometry with celestial dynamics to identify low-energy trajectories in systems modeled with CR3BP dynamics. The geodesic minimization program requires only an initial state and final position to find a low-energy trajectory for a spacecraft or determine that no energetically feasible path exists. This program is particularly useful in real-life applications where a space mission desires to go from one place to another with low or no $\Delta V$ required; for example: a free-return trajectory in the cislunar regime (as evidenced by the comparison against the Artemis II trajectory), in the Earth-Sun 3BP, or for future exploratory mission in the Earth-Sun or Sun-Jupiter 3BPs. This geodesic minimization scheme can be used to identify trajectories as a first cut that can then fed to other software that takes into account perturbations from the space environment. Other methods of representing geodesics, such as Chebyshev approximation, or other methods of geodesic minimization, for example, the geometric heat flow as mentioned in \cite{gessow2026}, could speed up solver performance and potentially be incorporated into this framework. Additionally, we can adapt this framework to other systems that have dissipative structures in their potential functions. One particular case of interest is modeling the potential gradients solar sails pass through using this framework by altering the $\beta(x,x)$ term of the Randers metric to encapsulate the non-conservative forces the solar sail encounters. Orbits characterized by the same Jacobi constant can be linked together in chains of homoclinic-heteroclinic trajectories; therefore, another future direction for this work is to chain geodesics together for long-term mission architectures \cite{koon1999}. In the future, we can additionally implement an iterative algorithm based on this framework to identify periodic closed loop orbits. 

\bibliography{sample}

\begin{thebibliography}{28}
\newcommand{\enquote}[1]{``#1''}
\providecommand{\natexlab}[1]{#1}
\providecommand{\url}[1]{\texttt{#1}}
\providecommand{\urlprefix}{URL }
\expandafter\ifx\csname urlstyle\endcsname\relax
  \providecommand{\doi}[1]{\discretionary{}{}{}https://doi.org/#1}\else
  \providecommand{\doi}[1]{\discretionary{}{}{}\urlstyle{rm}\url{https://doi.org/#1}}\fi

\bibitem[{Koon et~al.(2000)Koon, Lo, Marsden, and Ross}]{koon2000}
Koon, W.~S., Lo, M.~W., Marsden, J.~E., and Ross, S.~D., \emph{Dynamical Systems, the Three-Body Problem and Space Mission Design}, World Scientific, 2000.

\bibitem[{Poincaré(1905)}]{poincare1905}
Poincaré, H., \enquote{Sur les lignes geodesiques des surfaces convexes,} \emph{Transactions of the American Mathematical Society}, 1905.

\bibitem[{Poincaré(1896)}]{poincare1896}
Poincaré, H., \enquote{Sur les solutions périodiques et le principle de moindre action,} \emph{Comptes Rendus}, 1896.

\bibitem[{Conley(1968)}]{conley1968}
Conley, C.~C., \enquote{Low Energy Transit Orbits in the Restricted Three-Body Problems,} \emph{SIAM Journal on Applied Mathematics}, Vol.~16, No.~4, 1968, pp. 732--746.
\newblock \doi{10.1137/0116060}, \urlprefix\url{https://doi.org/10.1137/0116060}.

\bibitem[{R.(1969)}]{mcgehee1969}
R., M., \enquote{Some Homoclinic Orbits for the Restricted Three Body Problem.} Ph.D. thesis, University of Wisconsin, Madison, 1969.

\bibitem[{G{\'o}mez et~al.(1993)G{\'o}mez, Jorba, Masdemont, and Sim{\'o}}]{gomez1993}
G{\'o}mez, G., Jorba, {\`A}., Masdemont, J., and Sim{\'o}, C., \enquote{Study of the transfer from the {E}arth to a halo orbit around the equilibrium point {$L_1$},} \emph{Celestial Mechanics and Dynamical Astronomy}, Vol.~56, No.~4, 1993, pp. 541--562.
\newblock \doi{10.1007/BF00696185}.

\bibitem[{Belbruno and Miller(1987)}]{belbruno1987}
Belbruno, E., and Miller, J., \enquote{Lunar Capture Obits, a Method for Constructing Earth-Moon Trajectories and the Lunar GAS Mission,} Tech. rep., NASA JPL, 1987.

\bibitem[{Howell et~al.(1994)Howell, Mains, and Barden}]{howell1994}
Howell, K., Mains, D., and Barden, B., \enquote{Transfer trajectories from Earth parking orbits to Sun-Earth halo orbits,} \emph{Spaceflight mechanics 1994}, 1994, pp. 399--422.

\bibitem[{Parker and Anderson(2014)}]{parker2014}
Parker, J.~S., and Anderson, R.~L., \emph{Transfers to Lunar Libration Orbits}, John Wiley \& Sons, Ltd, 2014, Chap.~3, pp. 117--226.
\newblock \doi{https://doi.org/10.1002/9781118855065.ch3}, \urlprefix\url{https://onlinelibrary.wiley.com/doi/abs/10.1002/9781118855065.ch3}.

\bibitem[{He et~al.(2021)He, Ma, and Li}]{he2021}
He, B., Ma, P., and Li, H., \enquote{Properties of the lunar gravity assisted transfers from LEO to the retrograde-GEO,} \emph{Scientific Reports}, Vol.~11, No.~1, 2021, p. 18813.

\bibitem[{Stalos et~al.(1993)Stalos, Folta, Short, Jen, and Seacord}]{stalos1993}
Stalos, S., Folta, D., Short, B., Jen, J., and Seacord, A., \enquote{Optimum transfer to a large-amplitude halo orbit for the solar and heliospheric observatory (SOHO) spacecraft,} \emph{NASA STI/Recon Technical Report A}, Vol.~95, 1993, pp. 639--650.

\bibitem[{Richon et~al.(2022)Richon, Peterson, and Nicholson}]{richon2022}
Richon, K., Peterson, J., and Nicholson, A., \enquote{Flight Dynamics Planning and Operations Support for the JWST Mission,} \emph{2022 AAS/AIAA Astrodynamics Specialist Conference}, 2022, pp. AAS 22--611.

\bibitem[{Gessow et~al.(2025)Gessow, Tseng, Zafran, and Lopez}]{gessow2025}
Gessow, S.~G., Tseng, J., Zafran, E., and Lopez, B.~T., \enquote{Two-Impulse Trajectory Design in Two-Body Systems With Riemannian Geometry,} \emph{AIAA SCITECH 2026 Forum}, 2025, pp. AIAA 2026--0320.
\newblock \urlprefix\url{https://arxiv.org/abs/2508.11612}.

\bibitem[{Vaquero and Senent(2018)}]{vaquero2018}
Vaquero, M., and Senent, J., \enquote{Poincare: A Multi-Body, Multi-System Trajectory Design Tool,} Tech. rep., NASA JPL, 2018.

\bibitem[{Giorgini et~al.(1996)Giorgini, Yeomans, Chamberlin, Chodas, Jacobson, Keesey, Lieske, Synnott, Tang, and Vane}]{giorgini1996}
Giorgini, J.~D., Yeomans, D.~K., Chamberlin, A.~B., Chodas, P.~W., Jacobson, R.~A., Keesey, M.~S., Lieske, J., Synnott, S., Tang, W., and Vane, R., \enquote{JPL's {HORIZONS} on-line solar system data and ephemeris computation system,} \emph{AAS/Division for Planetary Sciences Meeting Abstracts \#28}, Vol.~28, 1996, p. 25.04.

\bibitem[{Li(2025)}]{li2025spray}
Li, Z., \enquote{From Spray to Metric: The Geometric Construction of the Jacobi Metric,} \emph{arXiv preprint arXiv:2511.01004}, 2025.

\bibitem[{Jaquier and Asfour(2022)}]{jaquier2022}
Jaquier, N., and Asfour, T., \enquote{Riemannian geometry as a unifying theory for robot motion learning and control,} \emph{The International Symposium of Robotics Research}, Springer, 2022, pp. 395--403.

\bibitem[{Szebehely(1967)}]{szebehely1967}
Szebehely, V., \emph{Theory of Orbits: The Restricted Problem of Three Bodies}, Academic Press, 1967.
\newblock \doi{10.1016/B978-0-12-395732-0}.

\bibitem[{Brouke(1968)}]{brouke1968}
Brouke, R., \enquote{Periodic Orbits in the Restricted Three Body Problem with Earth-Moon Mass,} Tech. Rep. 32-1168, Jet Propulsion Lab, California Institute of Technology, 1968.

\bibitem[{Lo et~al.(1999)Lo, Koon, Marsden, and Ross}]{koon1999}
Lo, M.~W., Koon, W.~S., Marsden, J.~E., and Ross, S.~D., \enquote{The Genesis Trajectory and Heteroclinic Connections,} \emph{AAS/AIAA Astrodynamics Specialist Conference}, 1999, pp. AAS 99--451.
\newblock \urlprefix\url{https://api.semanticscholar.org/CorpusID:12527852}.

\bibitem[{Bao et~al.(2000)Bao, Chern, and Shen}]{chen2000}
Bao, D., Chern, S.-S., and Shen, Z., \emph{An Introduction to Riemann-Finsler Geometry}, Springer, 2000.

\bibitem[{Liu and Nocedal(1989)}]{liu1989}
Liu, D.~C., and Nocedal, J., \enquote{On the limited memory BFGS method for large scale optimization,} \emph{Mathematical Programming}, Vol.~45, No.~1, 1989, pp. 503--528.
\newblock \doi{10.1007/BF01589116}.

\bibitem[{Grebow(2006)}]{grebow2006}
Grebow, J., Daniel, \enquote{Generating Periodic Orbits in the Circular Restricted Three-Body Problem with Applications to Lunar South Pole Coverage,} Master's thesis, Purdue University, 2006.

\bibitem[{Ross and Roberts-Tsoukkas(2025)}]{ross2025}
Ross, S., and Roberts-Tsoukkas, M., \enquote{Stable Low-Energy Prograde Earth-Moon Cycler Orbits,} \emph{2025 AAS/AIAA Astrodynamics Specialist Conference}, 2025, pp. AAS 25--621.

\bibitem[{Farquhar(1968)}]{farquhar1968}
Farquhar, R.~W., \enquote{The Control and Use of Libration Point Satellites,} Ph.D. thesis, Stanford University, 1968.

\bibitem[{Arenstorf(1963)}]{arenstorf1963}
Arenstorf, R., \enquote{Periodic Solutions of the Restricted Three-Body Problem Representing Analytic Continuations of Keplerian Elliptic Motions,} \emph{American Journal of Mathematics}, Vol.~85, No.~1, 1963, pp. 27--35.

\bibitem[{Folta et~al.(2022)Folta, Bosanac, Elliott, Mann, Mesarch, and Rosales}]{folta2022}
Folta, D., Bosanac, N., Elliott, I., Mann, L., Mesarch, R., and Rosales, J., \enquote{Astrodynamics convention and modeling reference for lunar, cislunar, and libration point orbits,} Tech. rep., NASA GSFC, 2022.

\bibitem[{Gessow and Lopez(2026)}]{gessow2026}
Gessow, S.~G., and Lopez, B.~T., \enquote{Analysis of the Geometric Heat Flow Equation: Computing Geodesics in Real-Time with Convergence Guarantees,} , 2026.
\newblock \urlprefix\url{https://arxiv.org/abs/2510.11692}.

\end{thebibliography}

\end{document}